\documentclass[12pt,oneside]{amsart}
\usepackage{amscd,amsmath,amssymb,amsfonts}
\usepackage[all]{xy}
\usepackage{hyperref}
\usepackage{url}
\usepackage{stmaryrd}

\usepackage[a4paper, total={6in, 8in}]{geometry}

\usepackage{xcolor}

\usepackage{upgreek}

\theoremstyle{plain}
\newtheorem{thm}{Theorem}
\newtheorem{lem}[thm]{Lemma}
\newtheorem{cor}[thm]{Corollary}
\newtheorem{prop}[thm]{Proposition}

\theoremstyle{definition}

\newtheorem{defn}[thm]{Definition}

\newtheorem{claim}[thm]{Claim}
\newtheorem{rmk}[thm]{Remark}
\newtheorem{rmks}[thm]{Remarks}
\numberwithin{thm}{section}
\numberwithin{equation}{section}

\newcommand{\p}{\partial}

\newcommand{\ml}[2]{\begin{multline}\label{#1}#2 \end{multline}}
\newcommand{\ga}[2]{\begin{gather}\label{#1}#2 \end{gather}}

\newcommand{\surj}{\twoheadrightarrow}

\newcommand{\sO}{{\mathcal O}}

\newcommand{\F}{{\mathbb F}}
\newcommand{\G}{{\mathbb G}}

\newcommand{\N}{{\mathbb N}}
\renewcommand{\P}{{\mathbb P}}
\newcommand{\Q}{{\mathbb Q}}

\newcommand{\Z}{{\mathbb Z}}

\begin{document}

\title{ Hard Lefschetz and  Artin-Scholze vanishing theorems}
\author{H\'el\`ene Esnault \and K. V. Shuddhodan }
\address{Freie Universit\"at Berlin, Berlin,  Germany
}
\email{esnault@math.fu-berlin.de }
\address{Department of Mathematics, University of Notre Dame, Notre Dame, 
%IN 46556, 
USA}
\email{skadattu@nd.edu}
\thanks{ }

\maketitle
\begin{center}
    \text{Dedication}

  {\it  To Alexander Beilinson, on the occasion of his 70th birthday, with admiration and friendship.}
\end{center}

\begin{abstract}
Along the tower of \(\ell\)-th power maps of projective space and along the multiplication by \(\ell\)
tower of an abelian variety, the cohomology modulo \(\ell\) of a closed subvariety vanishes above its
dimension in the limit. We call these the Artin-Scholze vanishing theorems. In these towers the polarization
becomes divisible by \(\ell\), so the image of the Hard Lefschetz operator vanishes modulo \(\ell\) after
one step.

We define the \emph{defect} of an integral class above the middle degree as the least power of
\(\ell\) that brings it into this image. For suitable smooth subvarieties we prove that each step of
the tower lowers the defect until it is zero, annihilates the classes modulo \(\ell\) above the middle
degree, and lifts those in the middle degree to integral classes. The same also holds for a third tower,
defined by an isotropic sublattice of the Tate module.
\end{abstract}
\section{Introduction}\label{sec:intro}
In \cite{Sch14}, Peter Scholze formulates and proves in Theorem~17.3 what meanwhile is called the {\it Artin-Scholze vanishing theorem}:  On the projective space $\P^N$ over an algebraically closed field $k$ of characteristic  $0$  one fixes coordinates $(x_0:\ldots : x_N)$ and a prime number $\ell$. They define a  tower of covers $ u_n \colon \P^N\to \P^N, \ (x_0:\ldots: x_N)\mapsto (x_0^{\ell^n}: \ldots: x_N^{\ell^n})$. For any constructible sheaf $\mathcal F$  of $\mathbb F_\ell$ modules on $\P^N$, one defines $\mathcal F_n=u_n^*\mathcal F$ with transition maps $ H^q(\P^N, \mathcal F_n)\to H^q(\P^N, \mathcal F_{n+1})$.   The theorem then says that ${\rm colim}_n H^q(\P^N, \mathcal F_n)$ is equal to $0$ if $q> d$, where $d$ is the dimension of the support of $\mathcal F$.  This is a remarkable theorem of a new kind which challenges our intuition. The ramification along the coordinate hyperplanes becomes infinite  in the limit, so one could think that ultimately we compute cohomology of the extension by $0$ of $\mathcal F$, so the Artin vanishing theorem would precisely give vanishing for $q<d$. But no, Scholze  vanishing shows that the opposite happens, it is as if in the limit one computed cohomology of  the maximal extension of $\mathcal F$ restricted to the complement of the hyperplane coordinates, all the rest becomes $\ell$-divisible. In this note we'll use a more geometric language which is equivalent to the sheaf version. For any variety projective  $Y$ together with a finite morphism $Y\to \P^N$, $Y_n$ the pullback of $Y$ along $u_n$, ${\rm colim}_n H^q(Y_n, \F_\ell)$ is equal to $0$ for $q>d={\rm dim} (Y)$.  Scholze in his contribution raises two questions in relation with his vanishing theorem. The first one concerns the method, so in fact the content of the theorem. He uses his newly developed perfectoid methods  for the proof, which yield by base change the theorem over all fields  $k$ algebraically closed of characteristic $0$, but does not say anything in characteristic $p\ne \ell$. The solution in characteristic $p \neq \ell$ has been then performed later on by Esnault in \cite{Esn21}. It relies on  say for brevity SGA methods, together with a bit of representation theory. The second point addressed by Scholze in a sibylline sentence is related to the Hard Lefschetz theorem.  As the Hard Lefschetz operator becomes $\ell$-divisible in the tower, the classes in its image die in the limit. This  raises the question of the defect to Hard Lefschetz in any characteristic $\ell\neq p$ on any $Y_n$ as above.  We can subdivide the question into two: (i)  If $Y_n$ is smooth, can we relate  Scholze's vanishing  theorem to the defect of {\it integral} Hard Lefschetz theorem directly? (ii) And if $Y_n$ is not smooth, can the defect of the rational Hard Lefschetz theorem be brought into relation with Scholze's vanishing theorem?  The aim of this note is to address (i)  in a  broader context which we explain now. 

In \cite[Remark~2.11]{BSS18}, Bhargav Bhatt, Christian Schnell and Scholze show ``the same'' Artin-Scholze vanishing theorem where the tower on $\P^N$ is replaced by the multiplication by $\ell$ tower on a fixed abelian variety where the base field $k$ is algebraically closed of characteristic $0$.  Again it is possible to apply perfectoid methods  in the same vein as Scholze's proof on $\P^N$. 
Interestingly the authors use the Mellin transform to solve the problem.  For a complex   abelian variety, the intuition comes the universal cover of the abelian variety being Stein. Again it does not solve the problem in characteristic $p\neq \ell$, after which the authors ask explicitly in {\it loc. cit}. Bhatt  in  \cite{Bha26} gave later on a new proof of the $\P^N$ case in  characteristic  $p\neq \ell$ which relies on the high ramification mentioned above  in the tower. So it can not be extended to the abelian variety case. Ashutosh Roy Choudhury,  and Shuddhodan solved the problem on abelian variety in characteristic $p\neq \ell$  \cite{CS26} using the Mellin transform. As a polarization on the abelian variety becomes also $\ell$-divisible in the tower, we can raise again question (i)  in this context. 

The aim of this note is to  {\it directly relate Artin-Scholze vanishing theorem to the defect of integral Hard Lefschetz theorem} in essentially a unique proof applicable both in the $\P^N$ case and the case of an abelian variety. In order to be able to do so without touching the deep question of the defect of rational Hard Lefschetz, we need some smoothness assumption. In the $\P^N$ case $Y$ 
is finite \'etale over a smooth closed subvariety of $\P^N$ in good position with respect to the hyperplane coordinates, in the case over an abelian variety, $Y$ is a smooth projective intersection of ample divisors.  In addition, we construct another tower on an abelian variety which is not the multiplication by $\ell$ tower and  for which the method applies. We call it a lattice tower. To this aim we choose a saturated lattice in the Tate module and choose a polarization which is isotropic on it.   The polarization which we take in the tower is, unlike in the multiplication by $\ell$ tower on the abelian variety, an $\ell$-root of the pullback polarization.  See Section~\ref{sec:good_towers}. Our main theorem is summarized in Theorem~\ref{thm:main}. For any such good tower as we call them, we introduce  a numerical invariant called the {\it defect}  of a class in  $\mathbb Z_\ell$ cohomology beyond the dimension to be in the image of the Hard Lefschetz operator for the polarizations in the given tower, see Definition~\ref{defn:level}. 

\begin{thm}
 In those three cases (which are more explicit in the note), an \(\F_\ell\)-cohomology class beyond the
  middle dimension vanishes after a single pullback, an \(\F_\ell\)-cohomology class in the middle dimension
  lifts to an integral \(\Z_\ell\)-class after a single pullback, and the defect of a \(\Z_\ell\)-cohomology
  class beyond the middle dimension strictly decreases in the tower until it is equal to \(0\). So
  Artin-Scholze vanishing theorem becomes effective.
\end{thm}

The method of proofs is a very precise study of torsion phenomena in the tower. We use extensively a vanishing theorem, see Theorem~\ref{thm:wl}, which relies on the weak Lefschetz theorem, on Artin vanishing theorem and on duality, in order to relate cohomology with $\F_\ell$ coefficients to cohomology with $\Z_\ell$ coefficients. It does not rely on the Mellin transform. Once the $\F_\ell$ class lifts integrally,   one   computes the behavior in the tower of its defect. This rests  on the precise choice of the polarization at each level.

{\it Acknowledgement:} 
It is a pleasure to acknowledge an early  discussion with Alexander Beilinson on Scholze's   vanishing theorem over $\P^N$.  The first hope to prove the vanishing in characteristic $p\neq \ell$   was to be able to use Beilinson-Bernstein-Deligne's  theorem~\cite[Proposition~4.5.1]{BBD82} on the growth of cohomology on a product of curves in an \'etale tower.  Unfortunately it did not do it, one had to do differently in \cite{Esn21}, which  in turn  gives back the growth in a tower over a product of curves. It is to be noted that \cite[Theorem~4.4]{CS26} is a generalization of Beilinson-Deligne-Bernstein theorem {\it loc. cit.}.

It is our pleasure to dedicate this note to Sasha. The joy would be complete,
weren’t we surrounded by deadly wars conducted with warfare made highly efficient
through the work of mathematicians on Large Language Models. There is no AI use
in this article.

The first author thanks Harvard University Mathematics Department  and the Institute of Mathematics of
the Vietnam Academy of Sciences and Technology for excellent working conditions.

\section{Notation}

We gather the following notation in this section. Let $k$ be an algebraically closed field, $\ell\in k^\times$ be a prime,  $\Lambda$ be either of the following rings: $\mathbb F_\ell, \mathbb Z_\ell, \Q_\ell, \mathbb Z/\ell^m=\mathbb Z_\ell/\ell^m$. For $(u_n \colon Y_{n+1}\to Y_n)_{n \in \mathbb N}$ a tower of finite surjective morphisms on smooth projective varieties of dimension $d>0$, together  with an ample class $\theta_n \in H^2(Y_n, \mathbb Z_\ell)$. We ignore the Tate twists   as $k$ is algebraically closed, we set 
\begin{enumerate}
\item[(i)] $H^q_\infty (\Lambda)= {\rm colim}_{u_n} H^q(Y_n, \Lambda)$;
\item[(ii)] $C_n^i={\rm Coker} ( H^{d-i}(Y_n, \mathbb Z_\ell) \xrightarrow{\cup^i \theta_n}  H^{d+i}(Y_n, \mathbb Z_\ell)$).
\end{enumerate}
By Hard Lefschetz \cite[Th\'eor\`eme~4.1.1]{Del80}, $C_n^i$ is a finite abelian $\ell$-group.

\begin{defn} \label{defn:level}
For some $i \in \mathbb N$ such that $0<i \le d$, and some $y\in H^{d+i}(Y_n, \mathbb Z_\ell)$, we define  the {\it defect} of $y$ as
\ga{}{\delta_{n}^{i}(y)= {\rm min} \{r\in \N, \ \ell^r y\in \theta^i_n( H^{d-i}(Y_n, \mathbb Z_\ell))\}={\rm min} \{r\in \N, 0=\ell^r {\rm Im}(y)\in C_n^i\}.\notag}
\end{defn}  
In particular, $\delta_n^i(y)=0$ is equivalent to $y\in \theta^i_n (H^{d-i}(Y_n, \mathbb Z_\ell))$. 
 Define the properties
\ga{}{ (\star) \  \exists c_n, n_0 \in \mathbb N  \  \ {\rm such \ that} \ u_n^* \theta_n=\ell^{c_n} \theta_{n+1}  \ \forall n\ge n_0 \notag \\
(\star)_{>0} \ {\rm same \ as  } \  (\star) \ {\rm with} \ c_n>0.\notag}
The assumption $(\star)$ 
implies that $u_n^*$ maps $C_n^i$ to $C_{n+1}^i$ for all $n\geq n_0$. Under the condition  $(\star)$ we set
\begin{enumerate}
\item[(iii)] $C^i_\infty ={\rm colim}_{u_n, n\ge n_0} C_n^i$.

\end{enumerate}

\section{Good towers} \label{sec:good_towers}
\subsection{Subvarieties in good position in the torus $\mathbb G_m^N$ on $k$ of characteristic $ p\neq \ell$} \label{ss:torus}
We compactify the torus $\G_m^N$ on an algebraically closed field $k$ of characteristic $p\neq \ell$   to the projective space 
$\P^N$,  which yields homogeneous coordinates $(x_0:\ldots: x_N$) and the tower $(u_n\colon \P^N \to  \P^N, \ (x_0:\ldots: x_N)\mapsto (x_0^\ell :\ldots: x_N^\ell))_n$, see \cite[Theorem~17.3]{Sch14}  and \cite{Esn21}.  Let $X$ be smooth closed irreducible of dimension \(d<N\) in $\P^N$ and in good position\footnote{By this we mean that \(X \cap \bigcap_{a \in J}H_{a}\) should either be empty or smooth of codimension \(\#J\) for every subset \(J \subseteq \{0,1, \ldots, N\}\). Here \(H_{a}\) is the coordinate hyperplane \(x_{a}=0\) in \(\P^N\).} with respect to the linear hyperplanes $x_j=0$. Then $ X_n=X\times_{\P^N, u_0\circ \ldots \circ u_{n-1}} \P^N$ is smooth. 
We denote by ${\rm Tr}_X \colon  H^{2d}(X, \Z_\ell) \xrightarrow{\cong}  \Z_\ell$ the trace map. For $ \theta_n= [\sO(1)]|_{X_n}$, the following holds.

\begin{itemize}
\item[a)]  the condition $(\star)_{>0}$  for $c_n=1$;
\item[b)] ${\rm Tr}_{X_n} \theta_n^d=\ell^{n(N-d)} {\rm Tr}_X \theta_0^d$.
\end{itemize}

\begin{defn}
We call the tower $(X_n,u_n,\theta_n)$ the {\it mock Frobenius tower} of $X$. 

\end{defn}

\subsection{Covers of an abelian variety associated to an isotropic saturated sublattice of the Tate module on $k$ of characteristic $p\neq \ell$} \label{ss:latt}

Let $A$ be an abelian variety of dimension $g$ on an algebraically closed field $k$ of characteristic different from $\ell$. An ample class $\theta \in H^2(A, \mathbb Z_\ell)$ defines an alternating   form \(\langle -,- \rangle_\theta\) on the Tate module $T=T_\ell A= \varprojlim_n A [\ell^n]$, through the isomorphism \(H^2(A, \Z_\ell)={\rm Hom}(\wedge^2 T, \Z_\ell)\), and is non-degenerate rationally.  

We first fix a saturated lattice  $\Delta\subseteq T$ of rank $\rho$, so of corank $r=2g-\rho$.
We now define a tower $(u_n)_n$ associated to this choice as follows. Let $\Delta_n$ be the image of $\Delta$ in $A[\ell^n]$.  Then $\Delta=\varprojlim_n \Delta_n$ as we see e.g. choosing a basis $\Delta=\langle e_1,\ldots, e_\rho\rangle_{\Z_\ell}\subset T= \langle e_1,\ldots, e_{2g}\rangle_{\Z_\ell}$.  The system $A[\ell^{n+1}]\xrightarrow{\ell}  A[\ell^n]$ restricts to $\Delta_{n+1} \xrightarrow{\ell} \Delta_n$.  The commutative diagram  
\ga{}{\xymatrix{ \ar[d]_\ell A\ar[r]^{\ell^{n+1}} & A \ar[d]^{\rm Id}\\
A\ar[r]^{\ell^{n}} & A} \notag}
factors through
\ga{}{\xymatrix{ \ar[d]_\ell A \ar[r]^{\psi_{n+1}} \ar@/^2.0pc/[rr]^{\ell^{n+1}}   & \ar[d]_{u_n}A_{n+1}:= A/\Delta_{n+1}  \ar[r]^{f_{n+1}} & A \ar[d]^{\rm Id}\\
A\ar[r]^{\psi_{n}} \ar@/_2.0pc/[rr]^{\ell^{n}} & A_n:= A/\Delta_n  \ar[r]^{f_n} & A} \notag}
So $f_n$ is finite étale of degree $\ell^{n r }$ and $u_n$ is finite étale of degree $\ell^ r$. 

\begin{lem} 

The morphism $T_\ell(f_n) \colon T_\ell A_n\to T_\ell A$  is injective with image $\Delta + \ell^n T_\ell A$. 
\end{lem}
\begin{proof}
The injectivity is a general fact for isogenies of abelian varieties. The image contains $\Delta +\ell^n T_\ell A$ and is equal to it as we see e.g.  choosing a basis $e_j$ as above. 
\end{proof}

\begin{cor} \label{cor:An}
\begin{itemize}
\item[a)]  Identifying $T_\ell A_n$ with $\Delta+\ell^n T$,  the $\Z_\ell$-linear map $T_\ell u_n\colon T_\ell A_{n+1}\to T_\ell A_n$ becomes the  inclusion $\Delta + \ell^{n+1} T\subseteq \Delta+ \ell^{n} T$.
\item[b)]  $H^*(A_n, \mathbb Z_\ell)=\wedge^* {\rm Hom}(\Delta +\ell^nT, \mathbb Z_\ell)$ compatibly with $f_n^*, \ u_n^*$.
\item[c)] The morphisms $u_n \colon A_{n+1}\to A_n$ form a tower of connected \'etale finite covers of $A$ with group of Deck transformations $T/\Delta$. For $\Delta=0$ $u_n=\ell$ and $A_n=A$.

\end{itemize}
\end{cor}
We keep the same notation and assume, $\Delta$ is saturated of rank $\rho$ and corank $r=2g-\rho$ and  $\theta \in H^2(A,\Z_\ell)$ is an ample class. 
\begin{defn} \label{defn:iso}
The $\Delta$ is said to be {\it isotropic} for $\theta$  if  $\langle-,- \rangle_\theta $ is equal to $0$ on $\Delta \times \Delta$ (so in particular  $\rho \le g$).

\end{defn}

\begin{cor} \label{cor:Deltatower}
Let $L$ be an ample line bundle with class $\theta\in H^2(A, \Z_\ell)$. 
If $\Delta$ is isotropic for $\theta$, the following conditions hold.
\begin{itemize}
\item[a)] There is an ample line bundle $M_n$ on $A_n$ such that $f_n^*L=M_n^{\otimes \ell^{n}}$. We denote by $\theta_n \in H^2(A_n, \Z_\ell)$ its Chern class;
\item[b)] $(\star)_{>0}$ holds for $c_n=1$ for the prosystem $(u_n)$; 
\item[c)] ${\rm Tr}_{A_n}( \theta_n^g)=\ell^{n(g-\rho)} {\rm Tr}_A (\theta^g_0)$. 
\end{itemize}
\end{cor}
\begin{proof}
By Corollary~\ref{cor:An} b), $f_n^* \theta_0$ is the alternating form of $\theta_0$ restricted to $\Delta +\ell^n T$. As  $\theta_0$ is isotropic on $\Delta$ the value $ f_n^* \theta_0 $ on $\Delta+\ell^nT$ lies in $\ell^n H^2(A_n, \Z_\ell)$. Thus $f_{n}^{*}\theta_0$ maps to $0$ in $H^2(A_n, \mu_{\ell^n})$, which is to say that $f^*_nL$ is $\ell^n$-divisible in ${\rm Pic}(A_n)$. This defines $M_n$, uniquely up to tensoring with ${\rm Pic}(A_n)[\ell^n]$.  This implies a), b) and c) by projection formula. 
\end{proof}

\begin{defn} \label{defn:latticetower}
We call $(A_n, u_n,  \theta_n)$  the {\it lattice tower} associated to $(\Delta, \theta)$ and sometimes call $\theta_n$ a {\it divided  ample class}. 
\end{defn}

\begin{defn} 
We call $(A_n=A, u_n,  \theta_n= \theta)$  the {\it  multiplication by $\ell$   tower}, which is the lattice tower associated to $\Delta=0$ however   not with the   divided ample classes  but with the {\it  fixed  ample class} defined here. 
\end{defn} 

\subsection{Base change} \label{ss:finitemaps}
\begin{itemize}
\item[a)] 
For the mock Frobenius tower associated to $X$, we can replace $X$ by $Y$ where $\pi: Y\to X$ is a finite \'etale cover, $u_n$  and $\theta_n$ by their  pullbacks along $\pi$, which we still denote by $u_n$ and $\theta_n$.
By a slight abuse of notation we call the tower $(Y_n,u_n,\theta_n)$ a {\it  mock Frobenius tower } as well. 

\item[b)]  
For the lattice tower $(A_n, u_n, \theta_n)$ associated to $(\Delta, \theta)$, we can replace $A$ by  $Y$ where $Y\subset  A$ is a closed embedding of a smooth complete intersection of  ample divisors, 
 $u_n$  and $\theta_n$ by their  pullbacks, which we still denote by $u_n$ and $\theta_n$.
By a slight abuse of notation we call the tower $(Y_n,u_n,\theta_n)$ a {\it  lattice tower } as well. 
\item[c)] 
For the multiplication by $\ell$ tower  $(A_n, u_n,   \theta_n =\theta)$, we can replace $A$ by   $Y\subset A$ a smooth complete intersection of ample divisors,
  $u_n$  and $\theta_n$ by their  pullbacks, which we still denote by $u_n$ and $\theta_n$.
By a slight abuse of notation we call the tower $(Y_n,u_n, \theta_n)$ a {\it  multiplication by $\ell$ tower}  as well.  
\end{itemize}

 \begin{defn}
 We call a tower $(Y_n, u_n, \theta_n)$ of the kind a) b) c) above a {\it good tower}. The dimension of $Y$ will always be denoted by $d$.
 \end{defn}

\subsection{Aim of the note}
Once for all we fix a good  tower $(Y_n,u_n, \theta_n)$.
\begin{defn} 
We say that the {\it Artin-Scholze vanishing} theorem holds if $H^q_\infty(\F_\ell)=0$ for $q>{\rm dim} Y$. 
\end{defn}

The Artin-Scholze  vanishing theorem holds 
 by \cite[Theorem~17.3]{Sch14} for mock Frobenius towers in characteristic $0$, \cite[Theorem~1.2]{Esn21} and \cite[Theorem~0.4]{Bha26} for them in characteristic $p\neq \ell$, \cite[Remark~2.11]{BSS18} for the multiplication by $\ell$ towers in characteristic $0$, \cite[Theorem~1.3]{CS26} for them  in characteristic  $p\neq \ell$. In fact, the Artin-Scholze vanishing theorem holds in all those cases with a {\it weaker assumption}:  one does not assume any smoothness on $Y$ and $X$, but keeps the finiteness condition on $\pi$, as proved in the  list of quoted articles.  The finiteness condition is crucial, as blowing up smooth points in $X$ yields vertical simply connected components which split in the tower and thus violate Artin-Scholze vanishing condition.

The aim of this note is to relate the {\it  defect to an integral  Hard-Lefschetz   theorem} on $Y_n$ to Artin-Scholze vanishing theorem for a good tower.  In doing so we lose some generality for the vanishing itself, however we shed light on 
the vanishing making  it more precise and effective.

\section{Defect of integral  Hard Lefschetz in the limit}
Let $(Y_n, u_n, \theta_n)$ be as a good tower.  We denote by $u_{n,j} \colon Y_{n+j}\to Y_n$ the composite map $ u_n\circ \ldots \circ u_{n+j-1}$.  Then $(\star)_{>0}$ implies
\ml{}{ (\star \star) \  \forall   j\ge 0, \  \forall y\in H^{d-i}(Y_n, \Z_\ell), \  \ u_{n,j}^*(\theta_n^i y)=\ell^{i \kappa(j)} \theta_{n+j}^i u_{n,j}^* (y) \\
{\rm with} \ \kappa(j)=c_n+c_{n+1}+\ldots+ c_{n+j-1}  \ge j. 
\notag}
We define $C_\infty^{d+1}$ to be $0$. 
\begin{prop} \label{prop:limit}
For any $i\in \N$ with $1\le i\le d$ the following properties hold. 
\begin{itemize}
\item[a)] The injection $\Z_\ell \hookrightarrow \Q_\ell$ induces a split exact sequence 
$$0\to  H^{d+i}_\infty(\Z_\ell)_{\rm tors}\to  H^{d+i}_\infty(\Z_\ell)\to  H^{d+i}_\infty(\Q_\ell) \to 0.$$
\item[b)]$ C^i_\infty \xrightarrow{\cong} H^{d+i}_{\infty}(\Z_\ell)_{\rm tors}$.
\item[c)] The exact sequence $0\to \Z_\ell \xrightarrow{\ell} \Z_\ell \to \F_\ell\to 0$ induces an exact sequence 
$$0 \to C^i_\infty/\ell \to H^{d+i}_\infty(\F_\ell)\to C_\infty^{i+1}[\ell]\to 0.$$

\end{itemize}

\end{prop}

From Proposition~\ref{prop:limit} one immediately deduces the following corollary. 
\begin{cor} \label{cor:ind}
$C_\infty^i$ does not depend on the choice of $\theta$ such that  $(Y_n,u_n,\theta_n)$ is a good tower. 
\end{cor}
\begin{proof}[Proof of Proposition~\ref{prop:limit}]
For  any $i\in \N$ with $1\le i\le d$ we set $I_n^i= \theta_n^i (H^{d-i}(Y_n, \Z_\ell))$ and $I^i_\infty={\rm colim}_{u_n}  I^i_n\subset H^{d+i}_\infty(\Z_\ell)$.  By $(\star \star)$, $u_n^* I^i_n \subset \ell  I^i_{n+1}$ thus $I_\infty^i$ is an $\ell^\infty$ divisible $\Z_\ell$ module. Said differently, $I^i_\infty /I^i_{\infty, {\rm tors}}$ is a $\Q_\ell$ vector space. By the Hard Lefschetz theorem  $I_\infty^i / I^i_{\infty, {\rm tors}} = H^{d+i}_\infty(\Q_\ell)$. 
Moreover $I^i_\infty$ is  inserted in the exact sequence of $\Z_\ell$ modules $0\to I_\infty^i\to H^{d+i}_\infty(\Z_\ell)\to C_\infty^i\to 0$. 

So a) and b)  reduces to the following Claim. 
\begin{claim} 
The composite  map $I^i_\infty \to H^{d+i}_\infty(\Z_\ell)\to H^{d+i}_\infty (\Q_\ell)$ of $\Z_\ell$ modules is an isomorphism. 

\end{claim}
\begin{proof}
The claim is equivalent to $I^i_\infty$ being torsionfree. Let $\alpha\in I^i_\infty$ such that $\ell^b\alpha=0$  for some $b\in \N_{>0}$. The class $\alpha$ is the image of some $\theta_n^i x \in I^i_n$ which after replacing $n$ by a larger one we may assume to verify the vanishing $\ell^b \theta_n^ix=0$.  By the Hard Lefschetz theorem, $x \in H^{d-i}(Y_n, \Z_\ell) $ is then torsion, say $\ell^ex=0$ for some $e\in \N_{>0}$.  Thus for $j\ge e$, $(\star \star)$ implies $u_{n,j}^*(\theta_n^i x)
= \theta_{n+j}^i u_{n,j}^* (\ell^{i\kappa(j)}x)=0$ as 
$\kappa(j)\ge j\ge e.$

\end{proof}
As for c) we write the exact sequence $0\to H^{d+i}_\infty(\Z_\ell)/\ell \to H^{d+i}_\infty(\F_\ell)  \to  H^{d+i+1}_\infty(\Z_\ell)[\ell]\to 0$ and identify Kernel and Cokernel with $C_\infty^i/\ell $ and $C_\infty^{i+1}[\ell]$ respectively using the splitting in a). 
\end{proof}
Proposition~\ref{prop:limit} yields immediately the following corollary. 
\begin{cor} \label{cor:AS}
Let $(Y_n, u_n, \theta_n)$ be a good tower. Then
\begin{itemize}
\item[a)] the Artin-Scholze vanishing theorem  holds if and only if $C_\infty^1$ is divisible and $C_\infty^i =0$ for $2\le i\le d$;
\item[b)]  the Artin-Scholze vanishing theorem  holds and in addition the surjection  $\Z_\ell\surj \F_\ell$ induces a surjection
$H^d_\infty(\Z_\ell)\surj H_\infty^d(\F_\ell)$ if and only if $C_\infty^i=0$ for all $1\le i\le d$.
\end{itemize}

\end{cor}

\section{ Statement of the main theorem}

\begin{thm}[Main Theorem] \label{thm:main}
Let $(Y_n, u_n, \theta_n)$ be a good tower.  Then for all natural numbers $n\ge 0, m\ge 1, j\ge m$ the following holds. 
\begin{itemize}
\item[a)] For all $i\in \N$ with  $1\le i\le d$, all $y\in H^{d+i}(Y_n, \Z_\ell)$ then $$\delta^i_{n+j}(u_{n,j}^*y)\le {\rm max} \{\delta^i_n(y)-m, 0\}.$$
\item[b)] For $q>d$, the map $u_{n,j}^*\colon H^q(Y_n, \Z/\ell^m)\to H^q(Y_{n+j}, \Z/\ell^m)$ is equal to $0$.
\item[c)] Every class in $u_{n,j}^* H^d(Y_n, \Z/\ell^m)$ lifts to an integral class in $H^d(Y_{n+j}, \Z_\ell)$.
\end{itemize}

\end{thm}
\begin{rmks} \label{rmks:main}
\begin{itemize}
\item[$\alpha$)] b) implies the Artin-Scholze vanishing theorem with $\Z/\ell^m$ coefficients.
\item[$\beta$)] a) in the limit is equivalent to b) + c) for $m=1$ by Corollary~\ref{cor:AS} b).

\end{itemize}

\end{rmks}
 \section{The condition $(a^+)_j$} \label{sec:a}
 Let $(Y_n, u_n, \theta_n)$ be a good tower and we fix $i\in \N$ with $1\le i\le d$. We assume in addition 
the powers $c_n$ of $\ell$-division in the condition $(\star)_{>0}$  are all equal to $c$. Then $\kappa(j)=cj$ is $(\star \star)$  which then reads 
\ga{}{   \forall   j\ge 0, \  \forall x\in H^{d-i}(Y_n, \Z_\ell), \  \ u_{n,j}^*(\theta_n^i x)=\ell^{cij} \theta_{n+j}^i u_{n,j}^* (x).
\notag}
Assume $\delta_n^i(y)\le m$ and write $\ell^m y=\theta_n^i(x)$ for some $x\in H^{d-i}(Y_n, \Z_\ell)$. 
So
\ga{}{ \ell^m u^*_{n,j}(y)=\ell^{cij} \theta_{n+j}^i u_{n,j}^*x .\notag}
We set  $s=\lceil \frac{m}{ci}\rceil$,  the least integer with \(cis\ge m\).  Theorem~\ref{thm:main}  a) then implies that  for $j\ge s$, the class $t_j:=(u_{n,j}^*(y)- \ell^{cij -m} \theta_{n+j}^i u_{n,j}^*(x)) $ has defect equal to $0$ if additionally $j\ge m$. 

\begin{defn} \label{defn:aplus}
We say that $(a^+)_j$ holds for $x,y$ as above if $t_j=0$. 
\end{defn}
Clearly if $(a^+)_j$ holds for $x$ and $y$, then $(a^+)_{j+k}$ holds for any $k\in \N$. 
If \((a^+)_j\) holds for all such \(x\) and \(y\), then the bound of Theorem~\ref{thm:main} a) holds for
\(u_{n,j}^*\). Indeed, \(u_{n,j}^*y\) has defect \(0\) if \(\delta^i_n(y)\le m\), and for
\(\delta=\delta^i_n(y)>m\) and \(\ell^{\delta}y=\theta_n^i x\), the condition \((a^+)_j\) for \(x\) and
\(\ell^{\delta-m}y\) gives \(\ell^{\delta-m}u_{n,j}^*y=\theta_{n+j}^i(\ell^{cij-m}u_{n,j}^*x)\).

\begin{lem} \label{lem:aplus}
With the notation as above, assume $c_n=c \  \forall n$. Let $n \in \N, m\in \N_{>0}, i\in \N, 1\le i\le d$. Set $s=\lceil \frac{m}{ci}\rceil$ and take $j\ge s$. 
\begin{itemize}
\item[a)] If $(a^+)_j$ holds for all $y\in H^{d+i}(Y_n, \Z_\ell)$ and $x$ such that $\ell^m y=\theta_n^ix$, then every class in $H^{d+i-1}(Y_n, \Z/\ell^m)$ lifts integrally in $H^{d+i-1}(Y_{n+j}, \Z/\ell^m)$.
\item[b)] If every class in $H^{d+i-1}(Y_{n+s}, \Z/\ell^m)$ lifts integrally in $H^{d+i-1}(Y_{n+j}, \Z/\ell^m)$, then $(a^+)_j$ holds for all $x,y$ with $\ell^my=\theta_n^i(x)$.
\end{itemize}
\end{lem}
\begin{proof}
We just write the exact sequence 
$0\to H^{d+i-1}(Y_n, \Z_\ell)/\ell^m\to H^{d+i-1}(Y_n, \Z/\ell^m) \xrightarrow{\p} H^{d+i}(Y_n, \Z_\ell)[\ell^m]\to 0$ on which we translate the assumptions. 

\end{proof}
 \section{Proof of Theorem~\ref{thm:main} for the mock Frobenius tower}
 
Recall  version of the weak Lefschetz theorem which we'll be using in the course of the proof. 
\begin{thm} \label{thm:wl}
Let $V$ be a variety   of pure dimension $e$ over an algebraically closed field $k$. 
Let $j\colon V\to \bar V$ be a   compactification  of pure dimension $e$.   Assume there is a closed subset $F$ of $V$ which is closed in $\bar V$ as well. 
Then if  $V\setminus F$ is smooth and $\bar V \setminus F$ is covered by $s$ affine open subvarieties, it holds 
$H^q(V, F,\Lambda)=0$ for $q\le e-s$. 
\end{thm}
\begin{proof}
For notational simplicity, we drop $\Lambda$ in the notation for the cohomology.   We introduce the following notation
\ga{}{\xymatrix{  V\ar[r]^j& \bar V\\
\ar[u]^{a^\circ} V\setminus F \ar[r]^{j^\circ} & \bar V\setminus F \ar[u]_a
}\notag}
for all the open embeddings concerned. 
By Verdier duality \cite[1.1.2-1.1.3]{BBD82}, denoting by $D_{\bar V}$ etc. the duality functors, it holds
\ga{}{ D_{\bar V}(Rj_* a^\circ_!) 
= j_! D_V(a^\circ_!) = j_! Ra^\circ_* D_{V\setminus F}.\notag}
As $F\cap  G=\varnothing$ with $G=\bar V\setminus V$,  it holds
\ga{}{ j_! Ra^\circ_* D_{V\setminus F}= Ra_* j^\circ_! D_{V\setminus F} \ {\rm thus} \ H^q(V,F)^\vee = H^{-q}(\bar V\setminus F, j^\circ_! D_{V\setminus F}(\Lambda)).\notag}
 As $V\setminus F$ is smooth, $D_{V\setminus F}(\Lambda)=\Lambda[2e]$.
We conclude
\ga{}{ H^q(V, F)^\vee= H^{2e-q}(\bar V\setminus F, j_!^\circ \Lambda).\notag}
 We now apply Artin vanishing theorem~\cite[Th\'eor\`eme~3.1]{Art73} to the Mayer-Vietoris sequence coming from the cover  of 
 $\bar V \setminus F$ by $s$ affine open subsets 
  to conclude  vanishing for  $2e - q > e + s - 1$ that is $q\le e-s$.

\end{proof}

\begin{rmk} 
Instead of using Verdier duality, we could also use directly  Gabber's purity theorem  \cite[Theorem~2.1.1]{Fuj02}
to compute the vanishing of $H^{q+1}_G(\bar V\setminus F)$  which appears in the exact sequence $H^q(\bar V,F)\to H^q(V, F)\to H^{q+1}_G(\bar V)$,
in the way it is done in  \cite[Lemma~2.1]{Esn03},  by stratifying $G$. This forces the assumption of the smoothness of  $\bar V$ along $G$. Then we have to apply Artin vanishing theorem in the  Mayer-Vietoris spectral sequence for compactly supported cohomology so one needs $\bar V\setminus F$ smooth as well. So in total  with this method one assumes  $\bar V$ smooth, which for this note is fulfilled in the applications.

\end{rmk}
Let $(Y_n,u_n,\theta_n)$ be a mock Frobenius tower. Fix $n \in \N, j\in \N_{>0}, i\in \N$ such that $1\le i\le d$. We define 
$D=Y_n \cap H_0\cap \ldots \cap H_{i-1}$ where the $H_s$ are the coordinate hyperplanes  pulled back to $Y_n$. By the transversality assumption and the \'etaleness of $\pi$, $Y_n, H_s$ are smooth and $\cup_s Y_n\cap H_s$ is a strict normal crossings divisor. 

\begin{prop} \label{prop:mock}
The following properties are verified. 
\begin{itemize}
\item[a)] The Gysin map $\gamma_D \colon H^{d-i}(D,\Lambda)\to H^{d+i}(Y_n, \Lambda)$ is surjective;
\item[b)] $u_{n,j}^* H^{d+i}(Y_n,\Lambda) \subseteq \ell^{ij} H^{d+i}(Y_{n+j},\Lambda)$;
\item[c)] For $i \ge 2, m\in \N$ with $j\ge m\ge 1$, $(a^+)_j$ holds with $\theta_n= [\sO(1)]=:h_n$.
\end{itemize}

\end{prop}

\begin{rmk} \label{rmk:chouille}

Proposition~\ref{prop:mock} shows:  a) and b) for $\Lambda=\Z/\ell^m$  and $ij\ge m$ imply $u_{n,j}^*=0$ and Theorem~\ref{thm:main} b)  holds. 
\end{rmk}
\begin{proof}[Proof of Proposition~\ref{prop:mock}]
The property a) is derived from Theorem~\ref{thm:wl} by duality.  

For b), we write $D''=(u_{n,j}^* D)_{\rm red}$ and $u''\colon D''\to D$ for the restriction of $u_{n,j}$ to $D''$. By a) it suffices to show $u_{n,j}^* \gamma_D(z)=\ell^{ji} \gamma_{D''}(u^{'' *}(z))$  for any $z\in H^{d-i}(D,\Lambda)$. This holds for \(z\) in any degree, as \(\gamma_D\) is the cup product with the class of \(D\) in \(H^{2i}_D(Y_n,\Lambda)\) followed by the map forgetting the supports, and \(u_{n,j}^*\) multiplies the class with supports of each \(Y_n\cap H_a\) by \(\ell^j\).

 For c), we set $Y_n^{H_0}=Y_n\cap H_0$. Since $i\ge 2$, then $d-i<d-1$ and hence restriction to $Y_n^{H_0}$ is an isomorphism in degree $(d-i)$ by Theorem~\ref{thm:wl}. Dually, the Gysin map $\gamma_{Y_n^{H_0}} \colon H^{d+i-2}(Y_n^{H_0},\Z_\ell) \to H^{d+i}(Y_n, \Z_\ell)$ is an isomorphism.  Let $\ell^my=h_n^i x$ and $z=\gamma^{-1}_{Y_n^{H_0}}(y)$. (Here to avoid confusion let us recall that $h_n$ is the class of $\sO(1)$ on $Y_n$ and that the upper index $i$ means the cup product in the Hard  Lefschetz map. By projection formula, it holds $\gamma_{Y_n^{H_0}} (h_n^{i-1}x|_{Y_n^{H_0}})= h_n^i x =\ell^my$. We deduce from it $\ell^mz=h^{i-1}_n x|_{Y_n^{H_0}}$.  We set similarly 
$Y_{n+j}^{H_0}:= Y_{n+j}\cap H_0$  and $u_{H_0}:= u_{n,j}|_{Y_{n+j}^{H_0}}$. Since $j\ge m$ we obtain
\ml{}{ u^*_{n, j} y= \ell^j \gamma_{Y_{n+j}^{H_0}}(u_{H_0}^*(z))= 
\ell^{j-m} \gamma_{Y_{n+j}^{H_0}}(u^*_{H_0} (\ell^m z))\\
=\ell^{j-m} \gamma_{Y_{n+j}^{H_0}} (u^*_{H_0}(h^{i-1}_n(x)|_{Y_n^{H_0}}))=
 \ell^{j-m+j(i-1)}\gamma_{Y_{n+j}^{H_0}}
 ((h^{i-1}_{n+j} u_{n,j}^*(x))|_{Y_{n+j}^{H_0}})\\
 =\ell^{ij-m} h^i_{n+j} u_{n,j}^*(x). \notag
}
This finishes the proof.
\end{proof}
\begin{rmks}
\begin{itemize} 
\item[a)] For the mock Frobenius pullback, with $\Z/\ell$ coefficients, a single pullback kills cohomology for $q>d$.  We refer to \cite[Section~5, Remark~3]{Esn21} which is the starting point of the proof presented here. 
\item[b)] For $j\ge m$, Proposition~\ref{prop:mock} implies Theorem~\ref{thm:main} b) for $q>d$ and  Theorem~\ref{thm:main} a) for $q \ge d+2$. 
For $i\ge 2$, if $\delta_n^i(y)\le m$, choose $x$ with $\ell^my=h_n^i(x)$. Then Proposition~\ref{prop:mock} c) implies $u_{n,j}^* y=h_{n+j}^i(\ell^{ij-m} u_{n,j}^*(x))$ which in turn implies $\delta^i_{n+j}(u_{n,j}^*(y))=0$ which implies Theorem~\ref{thm:main} a) for $q=d+i\ge d+2$.

\end{itemize}
\end{rmks}
\begin{proof}[Proof of Theorem~\ref{thm:main} a) for $i=1$ and Theorem~\ref{thm:main} c) for the mock Frobenius tower.]

We prove $(a^+)_j$ for $i=1$ and $j \ge m$. This implies Theorem~\ref{thm:main} a) for $i=1$  and by Lemma~\ref{lem:aplus} a) also Theorem~\ref{thm:main} c). To this aim we state the following lemma, preceding the subsequent theorem, the proofs of which is inspired by  \cite[Proposition~3.2]{Esn21}.

Let $n\in \N,  j\in \N_{>0} $ and $r=\ell^j$. Write  $Y_{n+j} \xrightarrow{w} W=Y_n\times_{\P^d, \Phi^j } \P^d\xrightarrow{v:={\rm pr}_1} Y_n$ with $w(y)=(u_{n,j}(y), [y_0:\ldots : y_d])$, where \(Y_n\to \P^d\) is the projection to the first \(d+1\) coordinates and $\Phi (x_0:\ldots: x_d)=(x_0^\ell:\ldots: x_d^\ell)$.  Let $h_W$ on $W$  be the polarization  $\sO_{\P^d}(1)$ pulled back from $\P^d$ to $W$. 
\begin{lem} \label{lem:factor}
  \begin{itemize}
  \item[a)] $W$ is smooth, $w$ is finite flat of degree $r^{N-d}$, $$v^* h_n =r h_W, w^*h_W=h_{n+j}.$$
  \item[b)] $w^*: H^q(W,\Lambda) \xrightarrow{\cong} H^q(Y_{n+j}, \Lambda)$ for $q<d$ or dually
  $w_* \colon H^q(Y_{n+j}, \Lambda)\xrightarrow{\cong} H^q(W, \Lambda)$ for $q>d$. 
  \end{itemize}

\end{lem}
\begin{proof} 
a) is essentially by construction.  As for b), as $w$ is fully ramified along the coordinate hyperplanes restricted to $Y_n$,  the constructible sheaf $w_* \Lambda$ inserts into a short exact sequence  $0\to  \Lambda\to  Rw_* \Lambda =w_*\Lambda  \to \mathcal F  \to 0$ where $\mathcal F$ is the extension by $0$ along the coordinate hyperplanes
of a local system  on their complement. As the complement of those on $Y_n$ is affine, we apply again Artin vanishing theorem to conclude. 

\end{proof}
\begin{thm} \label{thm:lift} Assume \(j(N-d)\ge m\).
\begin{itemize}
\item[a)] Let $i\in \N$ such that $1\le i\le d$ and $ji\ge m$, and let $y\in H^{d+i}(Y_n, \Z_\ell)$,  $x\in H^{d-i}(Y_n, \Z_\ell)$ satisfying $ \ell^my= h_n^i x $. Then $u_{n,j}^*(y)= \ell^{ij-m}h^i_{n+j} u_{n,j}^*(x)$. 
\item[b)] $u_{n,j}^* H^d(Y_n, \Z/\ell^m) \subset H^d(Y_{n+j}, \Z/\ell^m)$ lies in the image of $H^d(Y_{n+j}, \Z_\ell)$.

\end{itemize}

\end{thm}
\begin{proof}
We prove a). We factor $Y_{n+j}\xrightarrow{w} W\xrightarrow{v} Y_n$ as  Lemma~\ref{lem:factor}.  From $v^* h_n=\ell^j h_W$ and $ \ell^m y= h^i_n x$ we deduce that $\ell^m t_W=0$ where $t_W= v^*y-\ell^{ij-m}h_W^i v^*x$. As $w^*h_W= h_{n+j}$ we derive that $t_j= w^* t_W$. Since $w_* \colon H^{d+i}(Y_{n+j}, \Z_\ell) \xrightarrow{\cong} H^{d+i} (W, \Z_\ell)$ for $i\ge 1$ we conclude by the projection formula $w_*(t_j)= w_*w^* t_W=\ell^{j(N-d)}t_W=0$ as $j(N-d)\ge m$ and $t_W$ is $\ell^m$ torsion. 

We prove b).  First $\p( H^d(Y_n, \Z/\ell^m))=H^{d+1}(Y_n, \Z_\ell)[\ell^m]$. So $w_* \p u_{n,j}^* H^d(Y_n, \Z/\ell^m) = w_*w^* v^* \p ( H^d(Y_n, \Z/\ell^m))= \ell^{j(N-d)} v^* \p( H^d(Y_n, \Z/\ell^m))=0$ as $j(N-d)\ge m$.  On the other hand, $w_*$ is an isomorphism in degree $d+1$ by Lemma~\ref{lem:factor} b). We conclude that $\p (u_{n,j}^*( H^d(Y_n, \Z/\ell^m)))=0$ which is precisely b). 

\end{proof}
Theorem~\ref{thm:lift} a) shows that $(a^+)_j$ holds true for $1\le i\le d$ and for every $y\in H^{d+i}(Y_n, \Z_\ell)$ and $x\in H^{d-i}(Y_n, \Z_\ell)$ such that $\ell^m y=h_n^i x$. This implies Theorem~\ref{thm:main} a). Finally Theorem~\ref{thm:lift} b) is precisely Theorem~\ref{thm:main} c).  This finishes the proof.

\end{proof}
Together with Remark~\ref{rmk:chouille} we conclude the proof of Theorem~\ref{thm:main} for the mock Frobenius tower. 
\begin{rmk} \label{rmk:C}
In case $Y_n =X_n $, then $Y_n$ is connected. We obtain $C^d_n =\Z_\ell/\ell^{n(N-d)} {\rm deg}(X)\Z_\ell$,  the order of which tends to $\infty$ as $n$ tends to $\infty$. However, the defect of a given class keeps decreasing till it hits the  image of the Hard Lefschetz map.

\end{rmk}

\section{Proof of Theorem~\ref{thm:main} for a lattice tower and the multiplication by $\ell$ tower}
Let $(Y_n, u_n,\theta_n)$  be a lattice tower of dimension $d$.  We denote by $f_n \colon A_n\to A$ the covers of which the $u_n$ come from, where $Y\to A$ is the closed embedding of a smooth complete intersection of ample divisors. Say ${\rm dim}(A)=g$ so we have $g-d$ ample divisors.  We use the notation in Section~\ref{ss:latt} except that now the dimension of $A$ is $g$ (not $d={\rm dim}(Y)$, so ${\rm rank}\Delta=\rho \le g$ and $r= 2g-\rho \ge g\ge d$. 

\begin{lem}  \label{lem:tors}
The following properties are verified. 
\begin{itemize}
\item[a)] $H^q(A_n, Y_n)=0$ for $q\le d$.
\item[b)] The groups $H^q(Y_n, \Z_\ell)$ are torsion free.

\end{itemize}

\end{lem}
\begin{proof}
The property a) is a direct consequence of Theorem~\ref{thm:wl}. As $H^*(A_n, \Z_\ell)$ is torsion free, this implies b) for $q<d$. The short exact sequence $ 0\to \Z_\ell \xrightarrow{\ell} \Z_\ell \to \F_\ell \to 0$ induces the diagram of  short exact sequences
\ga{}{\xymatrix{ 0\ar[r] & H^{d-1}(Y_n, \Z_\ell)/\ell \ar[r] & H^{d-1}(Y_n, \F_\ell) \ar[r] & H^d(Y_n, \Z_\ell)[\ell] \ar[r] &0\\
0\ar[r] & \ar[u]^{\cong} H^{d-1}(A_n, \Z_\ell)/\ell \ar[r]  & \ar[u]^{\cong} H^{d-1}(A_n, \F_\ell) \ar[r] &\ar[r]  0=H^d(A_n, \Z_\ell)[\ell] \ar[r] &0
} \notag}
from which we infer $H^d(Y_n,\Z_\ell)[\ell]=0$ as well.  For $q>d$ by  Poincar\'e duality  $H^q(Y_n, \F_\ell)= H^{2d-q}(Y_n, \F_\ell)$ and the latter group receives surjectively $H^{2d-q}(Y_n, \Z_\ell)$. This implies that $H^q(Y_n, \Z_\ell)$ is torsion free for all  $2d-q<d$ as well. 
\end{proof}
Recall that we have the ample line bundles $L, M_n$,  that  $\Delta$ is isotropic for  the Chern class $\theta \in H^2(A, \Z_\ell)$  of $L$,  see Corollary~\ref{cor:Deltatower}, then $c=1$. We treat at the same time the case of the {\it  multiplication by $\ell$ tower   under the extra assumption that $Y\subset A$ is a smooth complete intersection of ample divisors}. In this case $\Delta=0$  and  recall that $\theta_n= \theta|_{Y_n}$ so $c=2$.

Let $n\in \N$, $j , m \in \N_{>0}$. 

\begin{prop} \label{prop:2cases} 
 For those two cases the following holds.
\begin{itemize}
\item[a)]   If $1\le i\le d$ and $cij\ge m$, then $(a^+)_j$ holds for any $x \in H^{d-i}(Y_n, \Z_\ell), \ y\in H^{d+i}(Y_n, \Z_\ell)$ with $\ell^m y=\theta_n^ix$. 
\item[b)] The map $u_{n,j}^*$ is equal to $0$ on $H^q(Y_n, \Z/\ell^m)$ for $q>d$ if and only if $j(r-d+1)\ge m$. 
\item[c)] Every class in $H^d(Y_n, \Z/\ell^m)$ is the reduction modulo $\ell^m$ of a class in $H^d(Y_n, \Z_\ell)$.

\end{itemize}

\end{prop}
\begin{proof}
c) results from Lemma~\ref{lem:tors}.  

We prove a). If $\ell^my=\theta^i_n(x)$ then from $(\star \star)$ we infer that $\ell^m u_{n,j}^*y= \ell^{cij} \theta^i_{n+j}u_{n,j}^*x$. Since $cij\ge m$ and $H^{d+i}(Y_{n+j}, \Z_\ell)$ is also torsion free we can divide to obtain $u_{n,j}^*y= \ell^{cij-m} \theta^i_{n+j} u_{n,j}^*x$. So $(a^+)_j$ holds for $cij\ge m$.

We prove b).  The Gysin isomorphism $H^{d+i}(Y_n, \Z/\ell^m)\xrightarrow{\cong} H^{2g-d+i}(A_n, \Z/\ell^m)$ commutes with $u^*_{n,j}$ as $u_{n,j}$ is étale. As $\Delta \subset T$ we can choose a splitting $T\cong \Delta\oplus  \Z_\ell^r$ yielding the isomorphism $\Delta\oplus \Z_\ell^r\cong \Delta +\ell^n T$ via $(x,y) \mapsto (x,\ell^ny)$.  By Corollary~\ref{cor:An}, $H^{2g-d+i}(A_n, \Z_\ell)=\wedge^{2g-d+i}  H^1(A_n, \Z_\ell)$ and $H^1(A_n, \Z_\ell)$ is dual to  $\Delta+ \ell^n T$, with the dual of $u_{n,j}^*$ corresponding to the inclusion  $\Delta +\ell^{n+j}T\to \Delta+ \ell^n T$. Thus in the dual basis, the pullback map $u_{n,j}^* \colon H^1(A_n, \Z_\ell) \to H^1(A_{n+j}, \Z_\ell)$ is written as ${\rm diag} (I_\rho, \ell^j  I_r)$ so $u_{n,j}^* \colon H^{2g-d+i}(A_n, \Z_\ell)\to  H^{2g-d+i}(A_{n+j}, \Z_\ell)$ is written as $\wedge^{2g-d+i}({\rm diag}(I_\rho, \ell^j I_r))$. 
Let \(k=2g-d+i\). In the basis of \(\wedge^k H^1(A_n, \Z_\ell)\) by the products \(e^*_S\) of \(k\) dual
basis vectors, \(u_{n,j}^*\) multiplies \(e^*_S\) by \(\ell^{j\nu(S)}\), where \(\nu(S)\) is the number of
elements of \(S\) among the last \(r\) indices. As \(S\) contains at most \(\rho\) of the first \(\rho\)
indices, \(\nu(S)\ge k-\rho=r-d+i\), with equality when \(S\) contains them all. So \(u_{n,j}^*\) is equal
to \(0\) on \(H^{d+i}(Y_n, \Z/\ell^m)\) if and only if \(j(r-d+i)\ge m\). This holds for all \(i\ge 1\)
if and only if \(j(r-d+1)\ge m\).
\end{proof}
\begin{rmk}
\begin{itemize}
\item[(i)] We conclude that Theorem~\ref{thm:main} holds true for the a lattice tower and the multiplication by $\ell$ tower under the condition that $Y$ is a smooth complete intersection of ample divisors. 
\item[(ii)] Combining Lemma~\ref{lem:tors} with Proposition~\ref{prop:limit} b), we obtain $C^i_\infty=0$. In particular by Proposition~\ref{prop:limit} c), we obtain the Artin-Scholze vanishing theorem in this case. It is to be observed that unlike the general proof for the general multiplication by $ \ell$  tower in \cite{CS26}, there is in this note  {\it no use of  the Mellin transform} (which for an article dedicated to Alexander Beilinson is perhaps not ideal $\ldots$), it uses Gysin, Weak Lefschetz, Hard Lefschetz,  and Verdier duality.

\end{itemize}

\end{rmk}

\section{ Effectivity for the defect of Hard Lefschetz in a multiplication by $\ell$ tower with $Y$ a smooth complete intersection of ample divisors}
Let $(Y_n, u_n, \theta_n)$ be such a tower, so  $\Delta=0$ and at each level $\theta_n=\theta|_{Y_n}$. We set $\Gamma_i=H^{d-i}(A,\Z_\ell) $   and $\Gamma_i^\vee={\rm Hom}_{\Z_\ell}( \Gamma_i, \Z_\ell)$ together with the pairing $b_\circ \colon \Gamma_i\to \Gamma_i^\vee,  \ 
 x \mapsto (y\mapsto {\rm Tr}_Y \theta^i xy\in \Z_\ell)$.

\begin{prop} Let \(1\le i\le d\) and \(n\ge 0\). Then the following holds. 
\begin{itemize}
\item[a)] $C_n^i\xrightarrow{\cong} \Gamma_i^\vee/\ell^{2n(g-d)}b_\circ(\Gamma_i)$ and the transition maps $C_n^i\to C_{n+1}^i$ correspond to multiplication by $\ell^{2g-d+i}$ on $\Gamma_i^\vee$.
\item[b)] A class of order $\ell^m$ in $C_n^i$ maps to $0$ in $C_{n+j}^i$  if and only if $j(d+i)\ge m$. 
\end{itemize}
\end{prop}
\begin{proof}
We prove a).
By Lemma~\ref{lem:tors} and duality it holds
\ga{}{ \Gamma_i \xrightarrow{ {\rm rest} \ \cong} H^{d-i}(Y_n, \Z_\ell) \xrightarrow{ \theta_n^i} H^{d+i}(Y_n, \Z_\ell) \xrightarrow{\rm Gysin} H^{2g-d+i}(A,  \Z_\ell) \xrightarrow{ \cong} \Gamma_i^\vee. \notag}
Viewed as a bilinear form on $\Gamma_i$ is it written as
\ga{}{ (x,y) \mapsto {\rm Tr}_{Y_n} (\theta_n^i xy)={\rm Tr}_A( \theta^i xy [Y_n]).\notag}
On the other hand, $[\ell]^*$ acts as multiplication by $\ell^q$ on $H^q(A,\Z_\ell)$ and $[Y_n]=\ell^{2n(g-d)}[Y]$. Thus  the Hard Lefschetz map on $Y_n$ with those identifications becomes  $\ell^{2n(g-d)}b_\circ$. This proves a). 

We prove b).  One has a factorisation
\ga{}{ u_{n,j}^* \colon C_n^i\xrightarrow{\ell^{j(d+i)}} C_n^i \xrightarrow{\ell^{2j(g-d)} } C_{n+j}^i \notag}
The right map is injective: by a) this is identified with
\ga{}{ \Gamma_i^\vee /\ell^{2n(g-d)}b_\circ(\Gamma_i) \xrightarrow{\ell^{2j(g-d)} }\Gamma_i^\vee/\ell^{2(n+j)(g-d)}b_\circ(\Gamma_i)\notag}
so to a class $\alpha$ in the kernel we associate a class $\beta$ in $\Gamma_i$ with the  relation $\ell^{2j(g-d)}\alpha=\ell^{2(n+j)(g-d)}b_\circ(\beta)$. Torsion freeness of $\Gamma_i^\vee$ enables one to conclude injectivity.  Thus a class of order $\ell^m$ in $C_n^i$ maps to $0$ in $C_{n+j}^i$ if and only if multiplication by $\ell^{j(d+i)}$ on it makes it to $0$, that is if and only if $j(d+i)\ge m$. Indeed, a class \(c\) of order \(\ell^m\) satisfies \(\ell^k c=0\) if and only if \(k\ge m\).
\end{proof}

\end{document}